\documentclass[11pt]{article}
\usepackage[T1]{fontenc}
\usepackage{lmodern}
\usepackage{amsmath,amsfonts,amsthm,amssymb,mathtools}
\usepackage{mathrsfs,graphicx,color,latexsym,calc}
\usepackage[colorlinks,bookmarksopen,bookmarksnumbered,citecolor=blue,linkcolor=red,urlcolor=blue]{hyperref}
\usepackage{enumitem}
\usepackage{authblk}
\usepackage{booktabs,array}
\usepackage{tikz}
\usepackage{float}

\allowdisplaybreaks[2]
\theoremstyle{plain}
\newtheorem{theorem}{Theorem}
\newtheorem{lemma}{Lemma}

\newtheorem{corollary}{Corollary}

\newtheorem{conjecture}{Conjecture}
\newtheorem*{conjecture*}{Conjecture}

\theoremstyle{definition}
\newtheorem{definition}{Definition}

\theoremstyle{remark}
\newtheorem{remark}{Remark}

\numberwithin{equation}{section}

\hypersetup{
  pdftitle={Resolvability of random Steiner triple systems},
  pdfauthor={Qian Bao, Yaojun Chen, Liangdong Fan},
  pdfsubject={Steiner triple systems and resolutions},
  pdfkeywords={Steiner triple systems, resolvability,
parallel classes, edge-colouring, absorption method}
}

\begin{document}

\title{Resolvability of random Steiner triple systems}
\author{Qian BAO, Yaojun CHEN, Liangdong FAN\thanks{
\itshape\protect\raggedright
Corresponding author. Email addresses:
\href{mailto:baoq@smail.nju.edu.cn}{\textcolor{black}{\mbox{baoq@smail.nju.edu.cn}}} (Q. Bao),
\href{mailto:yaojunc@nju.edu.cn}{\textcolor{black}{\mbox{yaojunc@nju.edu.cn}}} (Y. Chen),
\href{mailto:liangdongfan@smail.nju.edu.cn}{\textcolor{black}{\mbox{liangdongfan@smail.nju.edu.cn}}} (L. Fan).
}\\
{\small School of Mathematics, Nanjing University,
Nanjing 210093, P.R. China}}
\date{}
\maketitle
\begin{abstract}
A Steiner triple system is resolvable if its edges can be partitioned into perfect matchings. Fix $\kappa>0$ and let $H$ be a Steiner triple system of order $n$. We prove that, for sufficiently large $n\equiv3\pmod6$, $H$ is resolvable provided that the following holds: after the deletion of any set of at most $\kappa n$ points and of the edges of any subgraph of maximum degree at most $\kappa n$, every triple of surviving points has an absorber using eighteen additional points in the remaining subgraph. Together with a result of Ferber and Kwan, this confirms their conjecture (Forum Math. Sigma, 2020) that a uniformly random labelled Steiner triple system of order $n\equiv3\pmod6$ is resolvable with high probability.
\end{abstract}

\section{Introduction}
A \emph{Steiner triple system} of order $n$, denoted by $\mathrm{STS}(n)$, is a family $H$ of triples on a set $X$ of $n$ points such that every pair of distinct points of $X$ is contained in exactly one triple of $H$. The triples of $H$ are called edges. For any $x\in X$, the pairs obtained by removing $x$ from the edges containing $x$ form a partition of $X\setminus\{x\}$. Hence every point has degree $r=(n-1)/2$, and $H$ has $nr/3$ edges. A \emph{matching} is a set of pairwise disjoint edges, and a matching covering all points of $X$ is a \emph{perfect matching}, also called a \emph{parallel class}. A \emph{resolution} of $H$ is a partition of its edges into parallel classes. We say that $H$ is \emph{resolvable} if it admits a resolution. Each parallel class contains $n/3$ edges, and any resolution consists of $r$ parallel classes. We refer to the monograph of Colbourn and Rosa~\cite{rosa} for background on triple systems.

Kirkman~\cite{kirkman1847} proved that a Steiner triple system of positive order $n$ exists if and only if $n\equiv1,3\pmod 6$. His schoolgirl problem~\cite{kirkman1850} asks for fifteen girls to be arranged in groups of three on seven days so that each pair walks together exactly once. The groups on one day form a parallel class, and the seven days form a resolution of an $\mathrm{STS}(15)$. Since a parallel class partitions $X$ into triples, an $\mathrm{STS}(n)$ containing a parallel class must satisfy $3\mid n$, and hence $n\equiv3\pmod6$. Lu~\cite{lu} and, independently, Ray-Chaudhuri and Wilson~\cite{rcw} proved that a resolvable Steiner triple system exists for every $n\equiv3\pmod6$. However, Bryant and Horsley~\cite{bh} proved that for infinitely many $n\equiv3\pmod6$, there exists an $\mathrm{STS}(n)$ without a parallel class.

Although a Steiner triple system need not contain a parallel class, it is natural to ask how many points can be covered by a matching. Brouwer~\cite{brouwer} conjectured that every Steiner triple system contains a matching covering all but at most four points. Following partial results of Alon, Kim and Spencer~\cite{aks} and Keevash, Pokrovskiy, Sudakov and Yepremyan~\cite{kpsy}, Montgomery~\cite{mont} confirmed Brouwer's conjecture for all sufficiently large orders.

The \emph{chromatic index} $\chi'(H)$ is the minimum number of colours in a proper edge-colouring of $H$, where each colour class is a matching. Clearly, for $n\equiv3\pmod6$, $H$ is resolvable if and only if $\chi'(H)=r$. Pippenger and Spencer~\cite{ps} proved a general theorem implying that $\chi'(H)=r+o(n)$, and Kang, K\"uhn, Methuku and Osthus~\cite{kkmo} improved the error term. Extending a conjecture of Meszka, Nedela and Rosa~\cite{mnr} for cyclic systems, Rosa~\cite{rosa2015} conjectured that $\chi'(H)\le r+2$ for $n\equiv3\pmod6$ and $n>7$. Bryant, Colbourn, Horsley and Wanless~\cite{bchw} showed that the conjectured bound would be sharp for every sufficiently large such $n$, but conjectured that almost all such systems have chromatic index at most $r+1$.

It is therefore natural to ask whether a uniformly random labelled $\mathrm{STS}(n)$ is resolvable with high probability. We choose such a system uniformly from all Steiner triple systems on a fixed set $X$ of $n$ labelled points. Throughout the discussion of random systems, $n\to\infty$ through $n\equiv3\pmod6$, and an event holds \emph{with high probability} if its probability tends to one. Kwan~\cite{kwan} obtained asymptotically sharp estimates for the number of parallel classes in such a system, and Morris~\cite{morris} proved the existence of $\Omega(n)$ pairwise edge-disjoint parallel classes with high probability. Ferber and Kwan obtained the following improvement.

\begin{theorem}[Ferber--Kwan \cite{fk}]\label{thm:fk-packing}
With high probability, a uniformly random labelled $\mathrm{STS}(n)$ of order $n\equiv3\pmod6$ contains $(1/2-o(1))n$ pairwise edge-disjoint parallel classes.
\end{theorem}

The parallel classes in Theorem~\ref{thm:fk-packing} cover all but $o(n^2)$ edges. Kwan~\cite{kwan} asked whether a uniformly random labelled $\mathrm{STS}(n)$ is resolvable with high probability, and Ferber and Kwan formulated the following conjecture.

\begin{conjecture}[Ferber--Kwan \cite{fk}]\label{conj:fk}
A uniformly random labelled $\mathrm{STS}(n)$ is resolvable with high probability as $n\to\infty$ through $n\equiv3\pmod6$.
\end{conjecture}

Bowtell and Montgomery~\cite{bm} proved that a uniformly random Latin square of order $n$ admits a decomposition into $n$ transversals with high probability. When Latin squares are viewed as $3$-partite $3$-uniform hypergraphs, this result is the analogue of Conjecture~\ref{conj:fk}. However, part of their proof relies on the tripartite structure, which is not available for Steiner triple systems.

Before presenting our main result, we introduce some necessary notation. For a subgraph $G\subseteq H$ with point set $Y\subseteq X$, let $d_G(x)$ denote the number of edges of $G$ containing $x$, and let $\Delta(G)$ and $\delta(G)$ denote the maximum and minimum degrees of $G$, respectively. The \emph{link} of $x$ in $G$ consists of the pairwise disjoint pairs $e\setminus\{x\}$ over all edges $e\in G$ containing $x$. Let $B_G$ denote the incidence matrix of $G$, with rows indexed by its points and columns by its edges, whose $(x,e)$-entry is $1$ if $x\in e$ and $0$ otherwise. For $Y\subseteq X$, let $H[Y]$ denote the subgraph of $H$ induced by $Y$. For $J\subseteq H$, let $G\setminus J$ denote the subgraph obtained from $G$ by deleting the edges in $J$ without deleting any points. For a matching $M$, let $V(M)$ denote the set of points covered by $M$.

\begin{definition}\label{def:absorber}
An \emph{absorber} for a triple of points $\{x,y,z\}\subseteq X$ consists of a set $W\subseteq X\setminus\{x,y,z\}$ of eighteen points and two edge-disjoint matchings $A^+$ and $A^-$ such that
\[
 V(A^+)=W\cup\{x,y,z\} \quad\text{and}\quad V(A^-)=W.
\]
The points $x,y,z$ are called the \emph{roots} of the absorber. Note that $\{x,y,z\}$ need not be an edge of $H$. We say that $H$ has property $\mathsf R(\kappa)$ if, for every $F\subseteq X$ with $|F|\le\kappa n$ and every $J\subseteq H$ with $\Delta(J)\le\kappa n$, every triple of points in $X\setminus F$ has an absorber in $H[X\setminus F]\setminus J$.
\end{definition}

Ferber and Kwan~\cite{fk} used absorbers of this form in their study of random Steiner triple systems. We establish the following sufficient condition for resolvability.

\begin{theorem}\label{thm:main}
For each fixed $\kappa>0$, every sufficiently large $\mathrm{STS}(n)$ with $n\equiv3\pmod6$ and property $\mathsf R(\kappa)$ has a resolution.
\end{theorem}

\begin{corollary}\label{cor:random}
As $n\to\infty$ through $n\equiv3\pmod6$, a uniformly random labelled $\mathrm{STS}(n)$ has a resolution with probability tending to one.
\end{corollary}

Corollary~\ref{cor:random} establishes Conjecture~\ref{conj:fk}. The condition in Theorem~\ref{thm:main} is not necessary for resolvability. To see this, consider the $\mathrm{STS}(3^d)$, $d\ge2$, formed by the points and lines of the affine space $\mathbb F_3^d$. The lines of each direction form a parallel class, and hence this system is resolvable. On the other hand, the sum of the three points on each line is zero. If a triple $\{x,y,z\}$ has an absorber, then the sums of the points covered by $A^+$ and $A^-$ are both zero, which implies that $x+y+z=0$. In particular, the triple $\{0,e_1,e_2\}$ has no absorber, where $e_1$ and $e_2$ are the first two standard basis vectors of $\mathbb F_3^d$. Thus this system does not have property $\mathsf R(\kappa)$ for any $\kappa>0$.

\paragraph{Proof overview.}
To obtain a resolution of $H$, it suffices to find a proper edge-colouring of $H$ with $r$ colours. We first reserve a small set $A$ of edges whose colours can be changed later. We colour the edges outside $A$ so that edges of the same colour are pairwise disjoint, using a separate reserve of edges to fill the gaps along the way. For each colour, the points not covered by the edges of that colour outside $A$ must be covered by edges of that colour in $A$. We ensure that the required recolouring of $A$ preserves both the number of points covered by each colour and the number of colours covering each point within $A$. By using local absorbers, we prepare the exchanges between colours before the sets of uncovered points are known. These exchanges enable us to complete the resolution.

Section~\ref{sec:allocation} establishes the fractional allocation and rounding lemmas. Section~\ref{sec:completion} uses these lemmas and the recolouring theorem to prove Theorem~\ref{thm:main}. Section~\ref{sec:core} proves the recolouring theorem, and Section~\ref{sec:random-sts} proves Corollary~\ref{cor:random}. The routing lemma used in Section~\ref{sec:core} is proved in Appendix~\ref{app:routing}.

\section{Approximate allocation}\label{sec:allocation}

In this section we distribute the weight of each edge fractionally among the colours, and then round the resulting fractional allocation to obtain a matching in each colour.

For a positive integer $m$, let $[m]=\{1,\ldots,m\}$. For $Y\subseteq X$, let $\mathbf1_Y$ denote the indicator function of $Y$ on $X$. We write $\mathbin{\dot\cup}$ for disjoint union, and $a=b\pm t$ means that $|a-b|\le t$. For a subgraph $G\subseteq H$ and a set $Y\subseteq X$, we write $G[Y]$ for the subgraph of $G$ induced by $Y$.

Throughout this section, $G$ is a spanning subgraph of $H$, and each colour $i$ comes with a set $\Omega_i\subseteq X$ of \emph{allowed} points. We say that colour $i$ \emph{excludes} a point $x$ if $x\notin\Omega_i$. For a colour $i$ and a point $x\in X$, we call $(i,x)$ a \emph{cell}. The cell $(i,x)$ is \emph{allowed} if $x\in\Omega_i$, and it is \emph{covered} if some edge of colour $i$ contains $x$. For an edge $e\in G$, the pair $(e,i)$ is \emph{allowed} if $e\subseteq\Omega_i$. A fractional allocation assigns a weight $x_{e,i}$ to every pair $(e,i)$, where $x_{e,i}=0$ whenever $(e,i)$ is not allowed, and we write $x_i=(x_{e,i})_{e\in G}$ for the weight vector of colour $i$. Our aim is to colour edges of $G$ so that few allowed cells are left uncovered at each point and in each colour.

\subsection{Fractional allocation}

For a real vector $w$, let $\|w\|_\infty$ denote the maximum absolute value of its entries. The following lemma allows us to prescribe weighted degrees in a dense subgraph of $H$ while keeping the weights small.

\begin{lemma}\label{lem:degree-prescription}
Let $r\geq 3$ and let $\varnothing\ne Y\subseteq X$. Suppose that $F\subseteq H[Y]$ has point set $Y$ and that $d=\max_{x\in Y}(r-d_F(x))<r/5$. Then for every $a\in\mathbb R^Y$, there exists $v\in\mathbb R^F$ such that
\[
 B_Fv=a
 \qquad\text{and}\qquad
 \|v\|_\infty\leq\frac{5}{r-5d}\|a\|_\infty.
\]
\end{lemma}

\begin{proof}
For each $y\in Y$, define $\tau_y\in\mathbb R^H$ by
\[
 \tau_y(e)=
 \begin{cases}
  1/r,&y\in e,\\
  -1/(r(r-1)),&y\notin e.
 \end{cases}
\]
Since each point has degree $r$ and each pair of distinct points lies in exactly one edge, we have $B_H\tau_y=\mathbf 1_{\{y\}}$. For $w\in\mathbb R^Y$, let $Tw=\sum_{y\in Y}w(y)\tau_y$. Then $B_HTw$ agrees with $w$ on $Y$. Moreover, since every edge contains three points and $n-3=2(r-1)$,
\[
 \|Tw\|_\infty\leq
 \left(\frac{3}{r}+\frac{n-3}{r(r-1)}\right)
 \|w\|_\infty=\frac{5}{r}\|w\|_\infty.
\]

Let $Sw$ denote the restriction of $Tw$ to $F$. Each point of $Y$ lies in at most $d$ edges of $H$ that do not belong to $F$. Hence $\|B_FSw-w\|_\infty\leq d\|Tw\|_\infty\leq\frac{5d}{r}\|w\|_\infty$. Consequently,
\[
 \|B_FSw\|_\infty \geq \left(1-\frac{5d}{r}\right)\|w\|_\infty.
\]
Since $5d<r$, the linear map $B_FS:\mathbb R^Y\to\mathbb R^Y$ is injective, and therefore invertible. Let $w=(B_FS)^{-1}a$ and $v=Sw$. Then $B_Fv=a$ and
\[
 \|v\|_\infty\leq\frac{5}{r}\|w\|_\infty\leq\frac{5}{r-5d}\|a\|_\infty.
\]
\end{proof}

The next lemma uses such degree adjustments to transfer weight between colours.

\begin{lemma}\label{lem:allocation}
Let $r\ge3$ and $0<\eta\le10^{-6}$, and let $G\subseteq H$ satisfy $\Delta(H\setminus G)\le\eta r$. Consider a set of at least $r$ and at most $(1+\eta)r$ colours, where each colour $i$ has a set $\Omega_i\subseteq X$ of allowed points. Suppose that each colour excludes at most $\eta r$ points and that each point is excluded by at most $\eta r$ colours. Let each edge $e\in G$ have a weight $q_e\in[1-\eta,1]$. For each colour $i$, let $b_i(x)\in[1-\eta,1+\eta]$ for $x\in\Omega_i$ and $b_i(x)=0$ for $x\notin\Omega_i$. If $\sum_i b_i=B_Gq$, then there exist weights $x_{e,i}$, with $x_{e,i}=(1\pm40\eta)/r$ for every allowed pair $(e,i)$ and $x_{e,i}=0$ for every other pair, such that
\[
 \sum_i x_{e,i}=q_e\quad\text{for every edge }e\in G,\qquad B_G x_i=b_i\quad\text{for every colour }i.
\]
\end{lemma}
\begin{proof}
For an edge $e\in G$, let $\ell_e$ be the number of colours $i$ for which the pair $(e,i)$ is allowed, and for a point $x$, let $k_x$ be the number of colours $i$ with $x\in\Omega_i$. Then $(1-3\eta)r\le\ell_e\le(1+\eta)r$ and $k_x\ge(1-\eta)r$. We start with the uniform allocation $x^0_{e,i}=q_e/\ell_e$ on allowed pairs and $x^0_{e,i}=0$ elsewhere. On allowed pairs, $(1-\eta)/((1+\eta)r)\le x^0_{e,i}\le 1/((1-3\eta)r)$, so $|x^0_{e,i}-1/r|\le4\eta/r$. Let $z_i=b_i-B_Gx_i^0$ be the deficit of colour $i$. Each $z_i$ vanishes outside $\Omega_i$, and $\sum_i z_i=0$ since the edge totals are already correct.

We correct the deficits by transferring degree between pairs of colours. At each point $x$, the adjustment is divided equally among the $k_x$ colours allowed there. More precisely, for colours $i,j$, let $Y_{ij}=\Omega_i\cap\Omega_j$ and
\[
 a_{ij}(x)=
 \begin{cases}
 (z_i(x)-z_j(x))/k_x,& x\in Y_{ij},\\
 0,&x\notin Y_{ij}.
 \end{cases}
\]
A positive value of $a_{ij}(x)$ means that colour $i$ receives this amount of degree from colour $j$ at $x$, and a negative value means that the transfer goes in the opposite direction. We have $a_{ij}=-a_{ji}$ and, for $x\in\Omega_i$,
\[
 \sum_j a_{ij}(x)=z_i(x)-\frac{1}{k_x}\sum_{j:x\in\Omega_j}z_j(x)=z_i(x),
\]
where the last equality holds because $z_j(x)=0$ whenever $x\notin\Omega_j$ and $\sum_jz_j=0$. For $x\notin\Omega_i$, both sides vanish.

Next we bound the transfers. Let $x\in Y_{ij}$. The edges through $x$ that are allowed for both colours contribute equally to the initial degrees of $i$ and $j$ at $x$. At most $\eta r$ edges through $x$ are allowed for $i$ but not for $j$, since each point outside $\Omega_j$ rules out at most one such edge, and the same bound holds with $i$ and $j$ interchanged. Hence each of these two extra contributions lies in $[0,\eta/(1-3\eta)]$. Since moreover $|b_i(x)-b_j(x)|\le2\eta$, we obtain
\[
 |z_i(x)-z_j(x)|\le 2\eta+\frac{\eta}{1-3\eta},
 \quad\text{so}\quad \|a_{ij}\|_\infty\le 4\eta/r.
\]

Finally, we realise the transfers by edge weights. For each unordered pair of distinct colours, choose an ordering $i,j$. At each point of $Y_{ij}$, at most $3\eta r$ incident edges of $H$ are absent from $G[Y_{ij}]$. By Lemma~\ref{lem:degree-prescription}, applied with $Y=Y_{ij}$ and $F=G[Y_{ij}]$, there exists $v_{ij}\in\mathbb R^{G[Y_{ij}]}$ such that $B_{G[Y_{ij}]}v_{ij}=a_{ij}|_{Y_{ij}}$ and
\[
 \|v_{ij}\|_\infty
 \leq\frac{5}{r-15\eta r}\cdot\frac{4\eta}{r}
 \leq\frac{24\eta}{r^2}.
\]
Extend $v_{ij}$ by zero to all of $G$, let $v_{ji}=-v_{ij}$ and $v_{ii}=0$, and define $x_{e,i}=x^0_{e,i}+\sum_j v_{ij}(e)$. The transfers cancel on each edge, so the edge totals are unchanged, and the degrees of colour $i$ change by exactly $\sum_j a_{ij}=z_i$, so that $B_Gx_i=b_i$. Only allowed pairs are affected, since $v_{ij}$ is supported on edges inside $\Omega_i\cap\Omega_j$. Each entry changes by at most $(1+\eta)r\cdot24\eta/r^2\le25\eta/r$. Together with the initial error, the total deviation from $1/r$ on allowed pairs is at most $29\eta/r<40\eta/r$.
\end{proof}

\subsection{Rounding the fractional allocation}

We use the following two results to round the fractional allocation.

\begin{lemma}[Beck--Fiala \cite{bf}]\label{lem:bf-rounding}
Let $\mathcal{G}$ be a finite $4$-uniform hypergraph and $w:E(\mathcal{G})\to[0,1]$. Then there exists $w':E(\mathcal{G})\to\{0,1\}$ such that $w'(e)=w(e)$ whenever $w(e)\in\{0,1\}$, and
\[
    \left|\sum_{e\ni v}(w'(e)-w(e))\right|\le4
\]
for every $v\in V(\mathcal{G})$.
\end{lemma}

For a hypergraph $\mathcal{H}$, let $\Delta_2(\mathcal{H})$ denote its maximum codegree, that is, the maximum number of edges containing a given pair of distinct vertices. For a weight function $\omega:E(\mathcal{H})\to\mathbb{R}_{\ge0}$ and $F\subseteq E(\mathcal{H})$, let $\omega(F)=\sum_{e\in F}\omega(e)$.

\begin{lemma}[Ehard--Glock--Joos \cite{egj}]
\label{lem:egj-matching}
Fix an integer $k\ge2$ and $0<\beta<1$, and let $\varepsilon=\beta/(50k^2)$. Then the following holds for every sufficiently large $\Delta$. Let $\mathcal{H}$ be a $k$-uniform hypergraph satisfying
\[
    \Delta(\mathcal{H})\le\Delta,\quad
    \Delta_2(\mathcal{H})\le\Delta^{1-\beta},\quad
    |E(\mathcal{H})|\le\exp(\Delta^{\varepsilon^2}),
\]
and let $\mathcal{W}$ be a family of at most $\exp(\Delta^{\varepsilon^2})$ nonnegative weight functions on $E(\mathcal{H})$. Then there exists a matching $M$ in $\mathcal{H}$ such that
\[
    \omega(M)=(1\pm\Delta^{-\varepsilon})
    \frac{\omega(E(\mathcal{H}))}{\Delta}
\]
for every $\omega\in\mathcal{W}$ satisfying $\omega(E(\mathcal{H}))\ge\Delta^{1+\beta}\max_{e\in E(\mathcal{H})}\omega(e)$.
\end{lemma}

From now on, let $c=1/3200$.

\begin{lemma}\label{lem:rounding}
Let $\Omega_i\subseteq X$ for $i\in[r]$, where $|\Omega_i|\ge n/2$ for every $i$ and each point lies in at least $r/2$ of the sets $\Omega_i$. Suppose that $0\le x_{e,i}\le4/n$ on allowed pairs, $x_{e,i}=0$ whenever $e\not\subseteq\Omega_i$, $\sum_i x_{e,i}\le1$ for every $e\in G$, and $B_Gx_i=\mathbf1_{\Omega_i}$ for every $i\in[r]$. Then some edges of $G$ can be assigned allowed colours in such a way that each colour class is a matching and at most $Cn^{1-c}$ allowed cells are left uncovered in each colour and at each point, where $C$ is an absolute constant.
\end{lemma}
\begin{proof}
Assigning colour $i$ to an edge $e$ uses the edge $e$ and the three cells $(i,x)$ with $x\in e$. We make these four objects the vertices of an auxiliary edge $a_{e,i}$, one for each allowed pair $(e,i)$, where the edges of $G$ are regarded as distinct from the cells. A matching of auxiliary edges uses each edge of $G$ at most once. Moreover, two intersecting edges of the same colour would use a common cell, so in such a matching each colour class is a matching in $G$. Two distinct auxiliary edges share at most one vertex: if their underlying edges are equal, they share only that edge, and if their underlying edges are distinct, this follows from the Steiner property.

Let $D=\lfloor n/4\rfloor$ and assign weight $Dx_{e,i}\in[0,1]$ to each auxiliary edge $a_{e,i}$. The total weight at each allowed cell is $D$, while that at each edge of $G$ is at most $D$. By Lemma~\ref{lem:bf-rounding}, we can round the weights to zero or one in such a way that the hypergraph $\mathcal{H}$ consisting of the auxiliary edges of rounded weight one has maximum degree at most $\Delta=D+4$, and each allowed cell has degree at least $D-4$ in $\mathcal H$.

For each colour, and likewise for each point, let $S$ be its set of allowed cells, and give each $a\in\mathcal H$ the weight $\omega_S(a)=|a\cap S|$. On a matching, this weight counts exactly the cells of $S$ that are covered. Each weight is at most three, and
\[
 \sum_{a\in\mathcal H}\omega_S(a)=\sum_{v\in S}d_{\mathcal H}(v)
 \ge(D-4)|S|>3\Delta^{3/2}
\]
for large $n$, since $|S|\ge\min\{n/2,r/2\}$. Let $\mathcal{W}$ consist of the weight functions $\omega_S$ defined above. We apply Lemma~\ref{lem:egj-matching} with $k=4$, $\beta=1/2$ and $\varepsilon=1/1600$. We have $\Delta_2(\mathcal{H})\le1\le\Delta^{1/2}$. Since $\Delta=\Theta(n)$, both $|E(\mathcal{H})|=O(n^3)$ and $|\mathcal{W}|\le n+r$ are bounded by $\exp(\Delta^{\varepsilon^2})$ for sufficiently large $n$. Hence there exists a matching $M$ in $\mathcal{H}$ such that
\[
    \omega_S(M)\ge
    (1-\Delta^{-\varepsilon})\frac{(D-4)|S|}{\Delta}
\]
for every $S$. Consequently, $M$ leaves at most $(\Delta^{-\varepsilon}+8/\Delta)|S|=O(n^{1-c})$ cells of each $S$ uncovered.
\end{proof}

\section{Proof of Theorem~\ref{thm:main}}\label{sec:completion}

In this section, we deduce Theorem~\ref{thm:main} from the lemmas of Section~\ref{sec:allocation} and the recolouring theorem stated below.

Throughout this section and the next, fix $\kappa>0$ and let $H$ be an $\mathrm{STS}(n)$ with $n$ sufficiently large and $n\equiv3\pmod6$. We use the set of colours $I=[r]$. Fix $0<\gamma<c/100$ and let
\begin{equation}\label{eq:parameters}
 p=n^{-\gamma},\qquad g=p^{10},\qquad \kappa_0=\min\{\kappa,1/100\}.
\end{equation}

Independently for each cell $(i,x)\in I\times X$, place $x$ in $R_i$, in $T_i$, or in neither set with probabilities $p$, $p-g$ and $1-2p+g$, respectively. We call the points of $R_i$ and $T_i$ the \emph{roots} of colour $i$.

The next theorem provides a \emph{recolouring core} $A=\bigcup_{i\in I}A_i$, which is chosen before the sets $R_i'$ appearing in its statement are known. The core can be chosen to avoid any prescribed set of edges of small maximum degree. In the proof of Theorem~\ref{thm:main}, we shall reserve such a set of edges in order to cover the cells missed by an approximate colouring.

\begin{theorem}\label{thm:core}
Suppose that $H$ has property $\mathsf R(\kappa)$. Then there exists $\xi=\xi(\gamma)>0$ such that, with high probability over the choice of the roots, the following holds for every $J_0\subseteq H$ with $\Delta(J_0)\le\kappa_0 n/4$. There exist pairwise edge-disjoint matchings $A_i\subseteq H\setminus J_0$, $i\in I$, with $V(A_i)=C_i\mathbin{\dot\cup}T_i$, $C_i\cap R_i=\varnothing$, and
\[
 \max\left\{
 \Delta\left(\bigcup_{i\in I}A_i\right),
 \max_{i\in I}|C_i|
 \right\}
 \le n^{1-\xi}.
\]
Moreover, for every choice of sets $R_i'\subseteq R_i$ satisfying
\begin{equation}\label{eq:balance}
 |R_i'|=|T_i|\quad(i\in I),\qquad
 \sum_{i\in I}\mathbf1_{R_i'}(x)
 =
 \sum_{i\in I}\mathbf1_{T_i}(x)
 \quad(x\in X),
\end{equation}
the same edges can be repartitioned into matchings $A_i'$, $i\in I$, with vertex sets $C_i\mathbin{\dot\cup}R_i'$.
\end{theorem}

We defer the proof of Theorem~\ref{thm:core} to Section~\ref{sec:core}.

\begin{proof}[\bfseries{Proof of Theorem~\ref{thm:main}}]
Let $\rho=Cn^{-c}$, where $C$ is the constant from Lemma~\ref{lem:rounding}. By \eqref{eq:parameters}, we have $n^{-1/3}=o(g)$ and $\rho=o(g^2p^4)$. The argument runs as follows. After making the random choices, we colour most of the edges outside the core, and then cover the cells that are missed. For the remaining edges, we prescribe the number of edges that each colour must receive, and we show that a largest partial assignment missing an edge could be enlarged by moving two assigned edges. Finally, we recolour the core.

Choose the roots according to the distribution specified above. Independently of the roots, form a set $B\subseteq H$ by including each edge of $H$ independently with probability $g/2$. For $x\in X$, let $D_x=\sum_i(\mathbf1_{R_i}(x)-\mathbf1_{T_i}(x))$. With high probability, uniformly in $i$ and $x$,
\[
 D_x=gr\pm n^{2/3},\quad |R_i|-|T_i|=gn\pm n^{2/3},
 \quad |R_i|\sim pn.
\]
Moreover, with high probability each edge of $H$ lies in $(1+o(1))rp^3$ of the sets $R_i$, in the sense that all three of its points lie in the set. These estimates follow from Hoeffding's inequality and a union bound.

We shall need one further property of the roots. Let $s_0=\lceil p^{-4}\rceil$. With high probability, for every matching $P$ of $s_0$ edges of $H$ and every set $K$ of $s_0$ colours,
\begin{equation}\label{eq:pair}
 \text{there exist } a\in P\ \text{and }j\in K\ \text{with }a\subseteq R_j.
\end{equation}
Indeed, for fixed $P$ and $K$, the $s_0^2$ events $a\subseteq R_j$ with $a\in P$ and $j\in K$ are determined by pairwise disjoint sets of cells, and each of them occurs with probability $p^3$. There are at most $(n^2)^{s_0}n^{s_0}$ choices of $P$ and $K$. Hence the probability that \eqref{eq:pair} fails for some choice is at most $n^{3s_0}\exp(-p^3s_0^2)=o(1)$, since $p^3s_0\ge n^\gamma\gg\log n$.

For $i\in I$ and $x\in X$, let $d_{B,R_i}(x)$ denote the number of edges of $B$ through $x$ whose other two points lie in $R_i$. With high probability, for all $i$ and $x$,
\begin{equation}\label{eq:reservoir}
 d_B(x)=gr/2\pm n^{2/3}
 \quad\text{and}\quad d_{B,R_i}(x)\ge gp^2r/10.
\end{equation}
Indeed, since the pairs in the link of $x$ are disjoint, the two counts have binomial distributions with parameters $(r,g/2)$ and $(r,gp^2/2)$, respectively, and so Chernoff bounds and a union bound suffice. Summing the second bound in \eqref{eq:reservoir} over $x\in R_i$ also yields $3|B[R_i]|\ge |R_i|gp^2r/10$.

From now on, we fix an outcome of the random choices which has all of the above properties and for which the conclusion of Theorem~\ref{thm:core} holds. Since $\Delta(B)=o(n)$, we may take $J_0=B$ in Theorem~\ref{thm:core} to obtain the core $A=\bigcup_i A_i$ together with the sets $C_i$. Let $G=H\setminus(A\cup B)$ and $\Omega_i=X\setminus(C_i\cup R_i)$, and let $s=\sum_i\mathbf1_{\Omega_i}$, with value $s_x$ at the point $x$. In particular, $T_i\subseteq\Omega_i$.

At the point $x$, the colours need $s_x$ units of degree from $G$. Since $d_A=\sum_i(\mathbf1_{C_i}+\mathbf1_{T_i})$, the terms involving $C_i$ cancel and leave the surplus
\begin{equation}\label{eq:surplus}
 t_x=d_G(x)-s_x=D_x-d_B(x)=gr/2\pm2n^{2/3}.
\end{equation}
Reducing the weight of every edge of $G$ by $g/2$ accounts for almost all of this surplus. Indeed, $d=\Delta(H\setminus G)=o(r)$, and hence
\[
 \|t-(g/2)d_G\|_\infty\le 2n^{2/3}+gd/2=o(gr).
\]
By Lemma~\ref{lem:degree-prescription} with $Y=X$ and $F=G$, there exists $v\in\mathbb R^G$ such that $B_Gv=t-(g/2)d_G$ and $\|v\|_\infty=o(g)$. Thus the weights $q_e=1-g/2-v_e$ lie in $[1-g,1]$ and satisfy $B_Gq=d_G-t=s$.

We now apply Lemma~\ref{lem:allocation} to the $r$ colours with $\eta=10^{-8}$ and $b_i=\mathbf1_{\Omega_i}$. Its hypotheses are satisfied for large $n$: each colour $i$ excludes $|C_i|+|R_i|=o(r)$ points, each point $x$ is excluded by $d_A(x)+D_x=o(r)$ colours, and moreover $g=o(1)$ and $d=o(r)$. The resulting weights are at most $(1+40\eta)/r<4/n$ for large $n$, and they sum to at most one at each edge. Hence Lemma~\ref{lem:rounding} applies and yields a partial colouring of $G$ in which each colour class is a matching, and at most $\rho n$ allowed cells are left uncovered in any colour or at any point. We call these uncovered allowed cells \emph{holes}, and we denote the number of holes in colour $i$ and at the point $x$ by $h_i$ and $h_x$, respectively.

Next we repair the holes, using the edges of $B$. For each hole $(i,x)$ in turn, we choose a previously unused edge $xab\in B$ with $a,b\in R_i$ and assign it colour $i$. We call $a$ and $b$ the roots of this repair edge. We never use a point twice as a root in the same colour, and we stop using a point as a root once it has been used $\lceil gp^2 n/100\rceil$ times in total. Such a choice is always possible. Indeed, at most $2\rho nr$ root uses are needed, so at most $O(\rho n/(gp^2))=o(gp^2 n)$ points reach the limit. Earlier roots in colour $i$ exclude at most $2h_i$ edges through $x$, and at most $h_x+\lceil gp^2n/100\rceil$ edges through $x$ have already been used in earlier repairs. Since the pairs in the link of $x$ are disjoint, in total at most $(1/100+o(1))gp^2n$ choices are lost. This is less than the lower bound in \eqref{eq:reservoir}.

Let $J$ be the set of repair edges, let $D_i$ be the set of roots of the repair edges of colour $i$, and let $c_x=\sum_i\mathbf1_{D_i}(x)$. Thus $|D_i|=2h_i$ and $|J|\le\rho nr$, and the repaired matching in colour $i$ covers $\Omega_i\mathbin{\dot\cup} D_i$. Let $L$ be the set of edges outside the core that are still uncoloured. Then
\begin{equation}\label{eq:left}
 B\setminus J\subseteq L,\quad d_L(x)=D_x-c_x,
 \quad\text{and}\quad \Delta(L)\le2gr.
\end{equation}
Indeed, the core and the repaired matching in colour $i$ both cover $T_i$, and their degree vectors sum to $\mathbf1_X-\mathbf1_{R_i}+\mathbf1_{T_i}+\mathbf1_{D_i}$. Summing over all colours gives the formula for $d_L$, and the bound on $\Delta(L)$ follows from the estimate for $D_x$.

We now turn to the edges of $L$. Exactly $|T_i|$ points of $R_i$ must be left for the core, so colour $i$ needs
\[
 f_i=\frac{|R_i|-|T_i|-2h_i}{3}
\]
edges of $L$ inside $R_i\setminus D_i$. This number is an integer, since $n-|R_i|+|T_i|+2h_i$ counts the incidences of the triples in the two matchings already assigned colour $i$, and $3\mid n$. We have $f_i\sim gn/3$ uniformly in $i$, and summing the formula for $d_L$ in \eqref{eq:left} over $x$ gives $3|L|=\sum_x(D_x-c_x)=3\sum_i f_i$.

Choose pairwise edge-disjoint matchings $N_i\subseteq L[R_i\setminus D_i]$, $i\in I$, with $|N_i|\le f_i$ for every $i$, such that $\sum_i|N_i|$ is maximum. We regard the edges of $N_i$ as coloured $i$, and we call colour $i$ \emph{full} if $|N_i|=f_i$. Let $Z_i=D_i\cup V(N_i)$. We say that a colour $i$ is \emph{available} for an edge $a$ if $a\subseteq R_i\setminus Z_i$, irrespective of whether $i$ is full. We shall use the bounds
\[
 |Z_i|\le 2h_i+3f_i=O(gn),\quad
 |\{j:x\in Z_j\}|\le c_x+d_L(x)=D_x\le2gr.
\]

Suppose, for a contradiction, that an edge $e\in L$ remains uncoloured. Since $|L|=\sum_if_i$, some colour $i$ is not full. There is a colour $h$ available for $e$, since $e$ lies in $(1+o(1))rp^3$ of the sets $R_j$ and at most $6gr=o(rp^3)$ colours are lost at its three points. By maximality, every such colour $h$ is full. Fix one such colour $h$ and let $P$ consist of any $s_0$ edges of $N_h$. This is possible since $f_h\sim gn/3\gg s_0$, and $P$ is a matching since $N_h$ is one.

We next find colours from which an edge can be moved to $i$. The number of edges of $B[R_i]\setminus J$ avoiding $Z_i$ is at least $|B[R_i]|-|J|-|Z_i|\Delta(L)=\Omega(gp^3nr)$. Here the first term is $\Omega(gp^3nr)$ by \eqref{eq:reservoir}, and the losses are $O((\rho+g^2)nr)=o(gp^3nr)$. These edges belong to $L$, and all of them must be coloured, since otherwise we could add one of them to $N_i$. As each colour class has $O(gn)$ edges, these edges have $\Omega(p^3r)$ distinct colours. We discard every such colour $j$ for which $Z_j$ meets $V(P)$. The $3s_0$ points of $V(P)$ together exclude at most $6s_0gr=O(p^6r)=o(p^3r)$ colours. Since $s_0=o(p^3r)$, we can select a set $K$ of $s_0$ of the remaining colours.

By \eqref{eq:pair}, some edge $a\in P$ lies in $R_j$ for some $j\in K$. Since the colours whose sets $Z_j$ meet $V(P)$ were discarded, $j$ is available for $a$. By the choice of $K$, there is an edge $a'\in N_j$ for which $i$ is available. The three colours $h,i,j$ are distinct. Indeed, $i$ is not full whereas $h$ is full. Moreover, $j\ne h$ since $V(P)\subseteq Z_h$, and $j\ne i$ since $a'$ avoids $Z_i$. We can now make the following changes:
\[
 a'\colon j\longrightarrow i,\quad a\colon h\longrightarrow j,
 \quad e\colon \text{uncoloured}\longrightarrow h.
\]
Each receiving colour was available for its incoming edge. The colours $h$ and $j$ keep their sizes and $i$ gains one edge, which contradicts the maximality of $\sum_i|N_i|$. Thus all edges of $L$ are coloured, and $|N_i|=f_i$ for every $i$.

It remains to recolour the core. Let $R_i'=R_i\setminus(D_i\cup V(N_i))$. Then $|R_i'|=|R_i|-2h_i-3f_i=|T_i|$, and by \eqref{eq:left},
\[
 \sum_i\mathbf1_{R_i'}=\sum_i\mathbf1_{R_i}-\sum_i\mathbf1_{D_i}-d_L
 =\sum_i\mathbf1_{T_i}.
\]
These are exactly the two conditions in \eqref{eq:balance}, so Theorem~\ref{thm:core} allows us to recolour the core. After this recolouring, the three matchings of colour $i$ cover $C_i\mathbin{\dot\cup}R_i'$, $\Omega_i\mathbin{\dot\cup}D_i$ and $V(N_i)$, respectively. These three sets partition $X$, and the edges over all colours partition $H$. Hence the $r$ colour classes form a resolution of $H$.
\end{proof}

\section{Construction of the recolouring core}\label{sec:core}
To prove Theorem~\ref{thm:core}, we express each change of roots satisfying \eqref{eq:balance} as a family of switches, and we use absorbers to realise these switches in $H$.

For distinct colours $i,j$ and distinct points $x,y$, the \emph{switch} $[(i,x),(j,y)]$ moves colour $i$ from $x$ to $y$ and colour $j$ from $y$ to $x$. Its \emph{sources} are the cells $(i,x)$ and $(j,y)$, and its \emph{targets} are the cells $(i,y)$ and $(j,x)$. A family of switches is \emph{admissible} if each cell is a source of at most one of its switches and a target of at most one of its switches. The \emph{boundary} of a family of switches at a cell is the number of its switches with a target at that cell minus the number of its switches with a source there. Given sets $U_i\subseteq X$ for $i\in I$, a switch on colours $i,j$ and points $x,y$ is \emph{supported on the $U_i$} if $x,y\in U_i\cap U_j$. A \emph{request} is a family of such switches, possibly consisting of a single switch.

\subsection{From balanced roots to switches}
We adapt the cycle decomposition of Bowtell and Montgomery~\cite{bm}. A triangulation allows us to choose each intermediate point from the intersection of just three of the sets $U_i$. In the following lemma, $u>0$ is a real number and $U_i\subseteq X$ for $i\in I$.

\begin{lemma}\label{lem:transfers}
Suppose that $|U_i\cap U_j\cap U_k|\ge u^3n/2$ for all distinct $i,j,k\in I$. For each $i\in I$, let $R_i,T_i\subseteq U_i$ be disjoint sets with $|R_i|+|T_i|\le u^3n/100$. Then for every family of sets $R_i'\subseteq R_i$ satisfying \eqref{eq:balance}, there is an admissible family of switches supported on the $U_i$ whose boundary in each colour $i$ is $\mathbf1_{R_i'}-\mathbf1_{T_i}$, and which has no source $(i,x)$ with $x\in R_i$ and no target $(i,x)$ with $x\in T_i$.
\end{lemma}

\begin{proof}
Consider the directed bipartite graph with parts $X$ and $I$ which has an arc $x\to i$ for each $x\in T_i$ and an arc $i\to y$ for each $y\in R_i'$. By \eqref{eq:balance}, every vertex has equal indegree and outdegree, so we can remove simple directed cycles successively until no arc remains. If a cycle contains $x\to i\to y$, then colour $i$ is required to move from $x$ to $y$. A cycle with only two colours is handled by a single switch.

For a cycle with at least three colours, place the colours in cyclic order at the vertices of a convex polygon, and mark the side $i\to j$ by the point $x$ if the cycle contains $i\to x\to j$. We triangulate the polygon in such a way that each vertex lies in at most three triangles. To do this, list the vertices in cyclic order and cut off the first and the last remaining vertex alternately until three vertices remain, where each cut joins the two neighbours of the removed vertex. When a vertex first occurs in a cut, it is either removed or left at one end of the list. It can then occur in at most one cut at the other end before its own removal or the final triangle.

For each triangle $F$ with vertices $i,j,k$, choose a point $w_F\in U_i\cap U_j\cap U_k$. For each $a\in\{i,j,k\}$, this point is chosen to avoid all roots in $R_a\cup T_a$ and all points already chosen for triangles containing $a$, including those in other polygons. Such a choice is possible. Indeed, colour $a$ lies on $|T_a|$ cycles, so at most $3|T_a|$ such points have been chosen for it, and the total number of excluded points is at most $\sum_{a\in\{i,j,k\}}(|R_a|+4|T_a|)\le12u^3n/100<u^3n/2$.

Orient every triangle in the direction of the polygon. We use one switch for each side and each diagonal, as follows.
\begin{itemize}
\item For a side $i\to j$ marked $x$ and lying in the triangle $F$, we use $[(i,w_F),(j,x)]$.
\item For a diagonal directed $i\to j$ in the triangle $F$ and $j\to i$ in the triangle $F'$, we use $[(i,w_F),(j,w_{F'})]$.
\end{itemize}
The two points of each switch are distinct and belong to both supports. At a vertex $i$ of a triangle $F$, the outgoing edge of $F$ uses $(i,w_F)$ as a source and the incoming edge uses it as a target, so these two uses cancel. A side $i\to j$ marked $x$ contributes precisely the target $(i,x)$ and the source $(j,x)$ required by $i\to x\to j$. The root arcs are disjoint over the cycles, and the triangle points are distinct within each colour and avoid all its roots. This proves the admissibility, the asserted boundary, and both exclusions.
\end{proof}

\begin{figure}[H]
\centering
\begin{tikzpicture}[scale=0.8,>=stealth,thick]
\coordinate (A) at (-1.65,0.96);
\coordinate (B) at (1.65,0.96);
\coordinate (C) at (1.65,-0.96);
\coordinate (D) at (-1.65,-0.96);
\fill[teal!9] (A)--(B)--(C)--cycle;
\fill[blue!6] (A)--(C)--(D)--cycle;
\draw[->] (A)--node[above] {$x_2$} (B);
\draw[->] (B)--node[right] {$x_3$} (C);
\draw[->] (C)--node[below] {$x_4$} (D);
\draw[->] (D)--node[left] {$x_1$} (A);
\draw (A)--(C);
\node[above left] at (A) {$i_1$};
\node[above right] at (B) {$i_2$};
\node[below right] at (C) {$i_3$};
\node[below left] at (D) {$i_4$};
\node at (.69,.38) {$w_F$};
\node at (-.69,-.38) {$w_{F'}$};
\end{tikzpicture}
\caption{A cycle with four colours, triangulated by one diagonal into the triangles $F$ and $F'$.}\label{fig:quadrilateral}
\end{figure}
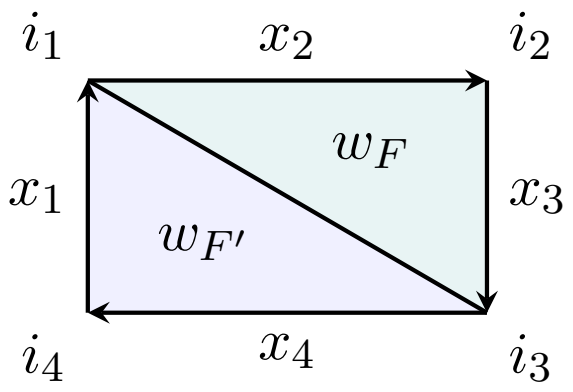

Figure~\ref{fig:quadrilateral} illustrates the construction for a cycle with four colours. The diagonal of the quadrilateral transfers colour $i_1$ from $w_{F'}$ to $w_F$ and colour $i_3$ in the opposite direction. Thus the full route of colour $i_1$ is $x_1\to w_{F'}\to w_F\to x_2$.

\subsection{Realising switches with absorbers}

We now use absorbers to realise a fixed list of switches. A \emph{label} is either an original colour or a temporary label called a \emph{helper}. Switches between labels, and their sources, targets and boundaries, are defined exactly as for colours. Helpers are assigned to colours only after all edges have been chosen. For a switch with source $(\alpha,x)$ and labels $\alpha,\beta$, we call $\beta$ the label \emph{opposite} to this source. For an absorber $P$, let $P^+$ and $P^-$ denote the two matchings in Definition~\ref{def:absorber}, where $P^+$ is the one covering the roots.

\begin{lemma}\label{lem:embedding}
Suppose that $H$ has property $\mathsf R(\kappa)$. Let $J$ be a finite set of helpers, let each label $\alpha\in I\mathbin{\dot\cup}J$ have a support $S_\alpha\subseteq X$, and consider a list of \emph{available} switches with labels in $I\mathbin{\dot\cup}J$ which has the following properties.
\begin{enumerate}[label=\textup{(\roman*)}]
\item Every available switch uses a helper and has all four of its cells in the supports.
\item Each helper has at most two support points, and at each of them its cell is a source of at most four available switches.
\item For any given source cell and any given opposite label, there is at most one available switch.
\end{enumerate}
Let $e_\alpha$ denote the number of available switches using the label $\alpha$, and suppose that
\[
 |S_i|+e_i\le\eta n\quad(i\in I),\quad
 |\{\alpha:x\in S_\alpha\}|\le\eta n\quad(x\in X).
\]
For each $i\in I$, let $R_i,T_i\subseteq S_i$ be disjoint sets such that no available switch has a source $(i,x)$ with $x\in R_i$ or a target $(i,x)$ with $x\in T_i$. If $\eta>0$ is sufficiently small in terms of $\kappa$, then for every $J_0$ as in Theorem~\ref{thm:core}, there are pairwise edge-disjoint matchings $A_i\subseteq H\setminus J_0$, $i\in I$, covering $T_i$ and avoiding $R_i$, with
$\max\{\Delta(\bigcup_i A_i),\,\max_i|V(A_i)|\}=O_\kappa(\eta n)$.
Moreover, for any sets $R_i'\subseteq R_i$, any admissible selection of available switches whose boundary is $\mathbf1_{R_i'}-\mathbf1_{T_i}$ in each original label $i$ and zero in every helper label recolours the same edges into matchings $A_i'$ with vertex sets $(V(A_i)\setminus T_i)\mathbin{\dot\cup}R_i'$.
\end{lemma}

\begin{proof}
We first describe the gadget which realises a single switch. For each cell $v=(\alpha,x)$ that is a source of an available switch, we use one \emph{entry edge} $e_v=xa_vb_v$ of label $\alpha$, which is shared by all available switches with this source. We also provide an entry for each cell $(i,x)$ with $x\in T_i$ that is not a source. Now consider an available switch $[v,w]$ with $v=(\alpha,x)$ and $w=(\beta,y)$. We take a new point $z$ and absorbers $P$ and $Q$ rooted at $\{a_v,b_v,z\}$ and $\{a_w,b_w,z\}$, respectively. The two \emph{local matchings} of the switch are
\[
 \underbrace{\{e_v\}\cup P^-\cup Q^+}_{\alpha}
 \quad\text{and}\quad
 \underbrace{\{e_w\}\cup P^+\cup Q^-}_{\beta},
\]
with the labels indicated. Both of them cover the four points accompanying the entries, the point $z$, and the internal points of both absorbers. Only the first covers $x$, and only the second covers $y$. Hence interchanging the two labels has exactly the effect required of the switch.

We now choose the points and edges of all gadgets. For each label $\alpha$, we maintain a set $F_\alpha$ of \emph{reserved} points, which is initially $S_\alpha$. We reserve $a_v,b_v$ in the label of $v$ and in every label opposite to $v$, and we reserve $z$ and the $36$ internal points of the two absorbers of a switch in both of its labels. Each new point must not yet belong to any of the sets in which it is to be reserved. All chosen edges of $H$ must be distinct and must avoid $J_0$.

We first bound the sizes of the reserved sets. Each helper $j$ satisfies $e_j\le4|S_j|\le8$, so there are at most $4\sum_\alpha |S_\alpha|$ available switches. A label $\alpha$ reserves at most $3|S_\alpha|+39e_\alpha$ points, counting its support, its own entries, the opposite entries and the $37$ further points of each switch. Thus, for some absolute constant $K$,
\[
 |F_i|\le K\eta n\ (i\in I),\quad |F_j|\le K\ (j\in J),
 \quad \sum_\alpha |F_\alpha|\le K\eta n^2.
\]
If $\eta n<1$, then all supports are empty and there is nothing to prove. Otherwise, choose $M$ sufficiently large in terms of $K$ and $\kappa_0$, and then $\eta$ sufficiently small. Call a point \emph{heavy} if it belongs to at least $M\eta n/2$ of the current sets $F_\alpha$. At most $2Kn/M$ points are heavy, and we avoid them whenever we choose a new point. The initial load of a point is at most $\eta n$, and a single choice adds at most $1+\max_\alpha e_\alpha=O(\eta n)$ memberships. Thus each point stays in at most $M\eta n$ of the sets $F_\alpha$. As long as the edges of each label form a matching within its reserved set, this also bounds the maximum degree of the set of chosen edges.

We install all the entries before choosing any absorber. For a cell $v=(\alpha,x)$, the sets in which $a_v,b_v$ must be new have a union of size $O(\eta n)$. Indeed, if $\alpha$ is an original label, then all opposite labels are helpers, whose reserved sets have bounded size, and if $\alpha$ is a helper, then there are at most eight opposite labels. The point $x$ is not yet covered in its label, because the points of earlier entries other than their sources avoid $S_\alpha$. At most $O(\eta n)+2Kn/M+M\eta n+\kappa_0n/4<r$ edges through $x$ are lost to these sets, to heavy points, to edges already chosen and to $J_0$. We choose one of the remaining edges through $x$ as $e_v$ and reserve its two other points.

Once the entries are in place, we treat the available switches one at a time. For a switch $[v,w]$ as above, choose $z$ outside $F_\alpha\cup F_\beta$ and outside the set of heavy points, and reserve it in both labels. We embed $P$ first and $Q$ second. For each of these two absorbers, let $D$ be the set of its three prescribed roots and let $\mathcal D$ be the current set of heavy points. We forbid the point set $(F_\alpha\cup F_\beta\cup\mathcal D)\setminus D$, which has size at most $2Kn/M+O(\eta n)<\kappa_0 n$. We also forbid all edges already chosen together with $J_0$, which have joint maximum degree at most $M\eta n+\kappa_0n/4<\kappa_0 n$. Since $\kappa_0\le\kappa$, $H$ has property $\mathsf R(\kappa_0)$, which supplies the absorber. We reserve its internal points in both labels before choosing the next absorber.

Each label remains a matching. Indeed, the point $z$ is covered once in each of the two labels. In label $\beta$, the only matching of the form $P^+$ that can use $a_v,b_v$ is that of the unique available switch with source $v$ and opposite label $\beta$. The same holds for $a_w,b_w$ in label $\alpha$. All other points of the two absorbers are new in both labels.

Now that all edges have been chosen, we merge each helper in turn into an original label whose current reserved set is disjoint from that of the helper and has size less than $M\eta n/2$. A merge cannot increase the load of any point. At most $KM\eta n$ original labels have reserved sets meeting that of the helper, and at most $2Kn/M$ original labels have reached the size limit. The sum of these two numbers is less than $r$, so a suitable original label exists. Each original label starts below the limit, and each merge adds at most $K\le M\eta n/2$ points to its reserved set. The resulting matchings $A_i$ therefore satisfy the required bounds. Their entries cover $T_i$, and the exclusion of sources together with the reservations keeps them disjoint from $R_i$.

It remains to verify the recolouring property. Let $\lambda$ map each label to its final colour, so that $\lambda(i)=i$ for $i\in I$. Given an admissible selection as in the statement, we activate all selected switches simultaneously, that is, we interchange the labels of the two local matchings of each selected switch. The absorber edges of distinct switches are distinct, and each shared entry is used by at most one selected switch, by admissibility. Hence every edge still has exactly one colour. Let $\partial_\alpha$ denote the boundary of the selection in the label $\alpha$. Then the new colour classes $A_i'$ satisfy
\[
 d_{A_i'}=d_{A_i}+\sum_{\lambda(\alpha)=i}\partial_\alpha
 =\mathbf1_{(V(A_i)\setminus T_i)\mathbin{\dot\cup}R_i'},
\]
since the helpers contribute zero. Each new degree vector has only zeros and ones, so each class is a matching on the required set.
\end{proof}

\begin{remark}
Theorem~\ref{thm:main} also holds with at most $a$ internal points per absorber for any fixed $a$, with the corresponding change in the hypothesis. Indeed, the two local matchings still differ only at $x$ and $y$, and the reservation bound becomes $3|S_\alpha|+(2a+3)e_\alpha$.
\end{remark}

\subsection{Proof of Theorem~\ref{thm:core}}
The request provided by Lemma~\ref{lem:transfers} depends on the sets $R_i'$. Lemma~\ref{thm:router}, which is stated and proved in Appendix~\ref{app:routing}, allows us to fix a list of switches for Lemma~\ref{lem:embedding} before these sets are known. For each such request, we can then select switches from the list which preserve the numbers of sources and of targets separately at each cell $(i,x)$ with $x\in U_i$.

\begin{proof}[\bfseries{Proof of Theorem~\ref{thm:core}}]
Let $u=p^{1/6}$. For each cell $(i,x)$ independently, place $x$ in exactly one of the sets $R_i$, $T_i$, $U_i\setminus(R_i\cup T_i)$ and $X\setminus U_i$, with probabilities $p$, $p-g$, $u-2p+g$ and $1-u$, respectively. This defines sets $U_i\supseteq R_i\cup T_i$, and the roots have the prescribed distribution. With high probability, $|U_i|\le2un$ for every $i$, every point belongs to at most $2ur$ of the sets $U_i$, and any three distinct sets $U_i$ have at least $u^3n/2$ common points. Moreover, $|R_i|+|T_i|\le4pn\le u^3n/100$ for large $n$. These properties follow from binomial concentration, applied to $O(n^3)$ events with means $\Omega(np)$.

Fix such an outcome. Lemma~\ref{thm:router} supplies a list of switches for all admissible requests supported on the $U_i$. From this list, we delete every switch that has a source $(i,x)$ with $i\in I$ and $x\in R_i$, or a target $(i,x)$ with $i\in I$ and $x\in T_i$, while keeping all supports. The resulting list satisfies the hypotheses of Lemma~\ref{lem:embedding} with $\eta=K_\gamma n^{-\gamma/50}$ for a constant $K_\gamma$. For each admissible $J_0$, that lemma provides the matchings $A_i$. Let $C_i=V(A_i)\setminus T_i$. The bounds of Lemma~\ref{lem:embedding} suffice with $\xi=\gamma/100$.

Now let sets $R_i'\subseteq R_i$ satisfying \eqref{eq:balance} be given. Lemma~\ref{lem:transfers} supplies an admissible request. Its implementation in the list preserves the numbers of sources and of targets separately at all original cells $(i,x)$ with $x\in U_i$, so none of its switches was deleted. At all other cells, its boundary is zero. Lemma~\ref{lem:embedding} now supplies the desired recolouring. Finally, an outcome of the joint choice of the roots and the sets $U_i$ for which the conclusion holds witnesses that the conclusion holds for the roots alone. Thus the conclusion holds with high probability under the prescribed distribution of the roots.
\end{proof}

\section{Random Steiner triple systems}\label{sec:random-sts}

To prove Corollary~\ref{cor:random}, it remains to show that a uniformly random labelled $\mathrm{STS}(n)$ has property $\mathsf R(\kappa)$ with high probability for some fixed $\kappa>0$. We use the following consequence of the results of Ferber and Kwan \cite{fk}, whose absorbers contain the two edge-disjoint matchings required in Definition \ref{def:absorber}.

\begin{lemma}[Ferber--Kwan \cite{fk}]\label{lem:fk-absorbers}
There are constants $\alpha,\kappa_1>0$ such that, with high probability, a uniformly random labelled $\mathrm{STS}(n)$ $H$ on $X$ contains a spanning subgraph $G$ with the following properties:
\begin{enumerate}
    \item $\delta(G)\geq\alpha n/2-o(n)$.
    \item For every $F\subseteq X$ with $|F|\leq\kappa_1n$, every spanning subgraph $G'$ of $G[X\setminus F]$ with $\delta(G')\geq0.9995\alpha n/2$ contains an absorber for every triple of distinct points in $X\setminus F$.
\end{enumerate}
\end{lemma}

\begin{proof}[\bfseries{Proof of Corollary~\ref{cor:random}}]
Fix $0<\kappa<\min\{\kappa_1,\alpha/20000\}$ and suppose that $H$ contains a spanning subgraph $G$ as in Lemma~\ref{lem:fk-absorbers}. We show that $H$ has property $\mathsf R(\kappa)$.

Let $F\subseteq X$ with $|F|\leq\kappa n$ and let $J\subseteq H$ with $\Delta(J)\leq\kappa n$. Since every pair of distinct points belongs to a unique edge of $H$, deleting $F$ removes at most $|F|$ edges through each point of $X\setminus F$. Hence
\[
\begin{aligned}
\delta(G[X\setminus F]\setminus J)
&\geq\delta(G)-|F|-\Delta(J)\\
&\geq\alpha n/2-o(n)-2\kappa n\\
&>0.9995\alpha n/2
\end{aligned}
\]
for sufficiently large $n$.

By Lemma~\ref{lem:fk-absorbers}, every triple of distinct points in $X\setminus F$ has an absorber in $G[X\setminus F]\setminus J$, and hence in $H[X\setminus F]\setminus J$. Thus $H$ has property $\mathsf R(\kappa)$, and by Theorem~\ref{thm:main}, $H$ has a resolution. Since the conclusion of Lemma~\ref{lem:fk-absorbers} holds with high probability, the corollary follows.
\end{proof}

\section*{Acknowledgements}

This research was supported by the National Key R\&D Program of China
under grant number 2024YFA1013900 and by the National Natural Science
Foundation of China (NSFC) under grant number 12471327.

\section*{Declaration on the use of generative AI}

The authors used ChatGPT (OpenAI) to assist in discussing proof strategies, simplifying proofs, checking mathematical arguments and calculations, and improving the exposition. All mathematical arguments and results were independently verified by the authors, who take full responsibility for the content of the manuscript.

\appendix
\section{Routing switches on a sparse set of cells}\label{app:routing}
In this appendix, we prove the routing lemma used in Section~\ref{sec:core}. We implement each switch along a path of points, and then implement each step of such a path along a path of labels. For related routing methods and rearrangeable networks, see Valiant and Brebner~\cite{vb} and Bene\v{s}~\cite{benes}.

\begin{lemma}\label{thm:router}
Let $0<\gamma\le1$, $u=n^{-\gamma/6}$, and $n/3\le r\le2n/3$. Let $U_i\subseteq X$ for $i\in I$, and suppose that $|U_i|\le2un$ for every $i\in I$ and $|\{i:x\in U_i\}|\le2ur$ for every $x\in X$. Then there is a fixed list of switches, on supports $S_i\supseteq U_i$ for the original labels and additional helper supports of size two, with the following properties. Every listed switch uses a helper and has all four of its cells in the supports. Each helper cell is a source of at most four listed switches, and for any given source cell and any given opposite label, there is at most one listed switch. With $e_i$ denoting the number of listed switches using the label $i$,
\[
 \max_i(|S_i|+e_i)=O_\gamma(n^{1-\gamma/50}),\qquad
 \max_x|\{\alpha:x\in S_\alpha\}|=O_\gamma(n^{1-\gamma/50}).
\]
Moreover, every admissible request supported on the $U_i$ has an admissible implementation in the list, that is, an admissible family of listed switches which has the same numbers of sources and of targets as the request at each cell $(i,x)$ with $i\in I$ and $x\in U_i$, and equal numbers of sources and targets at every other cell.
\end{lemma}

\begin{proof}
Let $\ell=\lceil\log n\rceil$ and $h=\lceil n^{\gamma/24}\rceil$. Partition the colours into $h$ groups of nearly equal size. For each unordered pair of groups, where the two groups may coincide, we call their union a \emph{block}. Thus each colour belongs to $h$ blocks, and the groups of any two colours specify one block, in which the requests on these two colours will be routed.

The routing within a block takes place in a layered graph, which we now construct. Choose $s$ maximal with $32\ell h^2(2s+1)2^s\le n$ and let $w=2^s$. Then $s=O(\ell)$ and $n/w=O(h^2\ell^2)$. In each block, we form $2s+1$ layers indexed by $0,\ldots,2s$, each consisting of $w$ nodes labelled by the binary words of length $s$. Nodes in consecutive layers are adjacent as follows. In each of the first $s$ steps, a word may change one bit, the bits being taken in the order $1,\ldots,s$, and in each of the last $s$ steps likewise, with the bits taken in the reverse order. In every step, the word may also retain its current bit. We replace every node $v$ by a set $P_v$ of $32\ell$ distinct points of $X$, where these sets are pairwise disjoint over all nodes and all blocks, and we join the sets of any two adjacent nodes completely. All these sets fit into $X$, since there are at most $h^2(2s+1)w$ nodes. We denote the union of these sets in the block $B$ by $W_B$.

Partition $X$ into $w$ buckets of nearly equal size, and write $\pi(x)$ for the binary label of the bucket containing $x$. In each block, we attach each point $x\in X$ to every point distinct from $x$ in the two sets $P_v$ of the first and of the last layer whose nodes bear the label $\pi(x)$. We may fix the placement of the sets $P_v$ and the bucket partition so that, for every colour $i$,
\begin{equation}\label{eq:buckets}
 |P_v\cap U_i|\le\ell\quad\text{for every }v,\qquad
 |\pi^{-1}(a)\cap U_i|\le\ell\quad\text{for every }a .
\end{equation}
Indeed, use a uniformly random injection for the placement and a uniformly random balanced partition for the buckets. Each of these intersections has a hypergeometric distribution with mean at most $O(u\ell+un/w)=o(1)$, since $uh^2\ell^2=o(1)$. The probability that it exceeds $\ell$ is at most $(e\,o(1)/\ell)^\ell=o(n^{-3})$, and there are $O(n^2)$ such intersections.

Now fix an admissible request supported on the $U_i$. The graph constructed above is already fixed, but the paths chosen below may depend on the request. For each switch of the request, on colours $i,j$ and points $x,y$ say, we choose a route in the block specified by $i$ and $j$. It leads from the node of the first layer labelled $\pi(x)$ to a uniformly random word in the middle layer, and thence to the node of the last layer labelled $\pi(y)$, setting one bit per step. The middle words are chosen independently, as in the two-phase routing scheme of Valiant and Brebner~\cite{vb}. After $t$ steps from either end, the first $t$ bits agree with the middle word and the remaining bits agree with the endpoint. For a fixed colour and a fixed node reached after $t\le s$ steps, at most $2^t$ initial buckets can reach the node. Each of them contributes at most $2\ell$ switches of the request using the colour, by~\eqref{eq:buckets} and the admissibility of the request at $x$. Each such switch reaches the node with probability $2^{-t}$. Hence the expected number of routes through the node which use the colour, called the \emph{load}, is at most $2\ell$. The same bound holds in the second half, by reading the routes backwards. Since the routes are independent, a Chernoff bound shows that the load is at least $12\ell$ with probability at most $(e/6)^{12\ell}$. By a union bound, we can fix routes for which the load is less than $12\ell$ at every node and in every colour. Note that this choice is made separately for each request, whereas the graph is fixed.

At each visited node $v$, we choose a representative in $P_v$ for each route, greedily. For a route on colours $i,j$, the sets $U_i$ and $U_j$ rule out at most $2\ell$ points of $P_v$. The routes already represented at this node and sharing a colour with the current route rule out at most $24\ell$ more. Hence the $32\ell$ points of $P_v$ suffice. The resulting path of points from $x$ to $y$ is simple, its interior points lie outside $U_i\cup U_j$, and it shares no interior point with any other path using either colour. Writing this path as $x=v_0,v_1,\ldots,v_m=y$, we replace the switch by the consecutive steps $[(i,v_t),(j,v_{t+1})]$, $0\le t<m$. These steps preserve the numbers of sources and of targets separately at the cells of the endpoints, and they have zero boundary at the cells of the interior points.

It remains to implement each step of a path of points by a sequence of switches using helpers. We index each internal link between the sets $P_v$ and each attachment separately, retaining its block and its role even if the same unordered pair of points occurs twice. For an index $b$ which is an internal link in the block $B$, its set of \emph{terminal} colours is $I_b=B$. For an attachment of the point $x$ in the block $B$, it is $I_b=\{i\in B:x\in U_i\}$. We omit all indices with fewer than two terminals. At any index, the pairs of colours of the steps using it form a matching, since each step has an interior endpoint and two paths sharing a colour have disjoint interiors.

For $a\ge2$ terminals, we use a Bene\v{s} network~\cite{benes} of order $m$, where $a\le m<2a$ and $m$ is a power of two. Its $2\log_2m-1$ stages of two-by-two switching elements route every permutation along disjoint wires. We regard the wires as vertices and join each incoming wire of a switching element to both of its outgoing wires. The resulting graph has $O(a\log(2a))$ vertices and maximum degree four. We attach each terminal to its own input and output wires, whose degrees were at most two. To connect the pairs of a matching of terminals, we orient the pairs, extend them to a permutation and retain the corresponding paths. These paths are pairwise vertex-disjoint and have only wires in their interiors. The wires will serve as helpers.

We give each index $b$ a private copy of such a graph on $I_b$, which we call its \emph{colour graph}. If the two points of the index $b$ are $v$ and $w$, then for each edge of its colour graph we list both orientations of the switch between $v$ and $w$ on the two labels of the edge. Every helper has support $\{v,w\}$ and is a source of at most four listed switches at either point. A pair of adjacent labels occurs at only one index, since every edge of a colour graph uses a private helper, and its two switches have opposite sources there, which gives the stated uniqueness. We give each original label $i$ the support $S_i=U_i\cup\bigcup_{B\ni i} W_B$. Now consider a step from $v$ to $w$ on colours $i,j$, and let $c_0=i,c_1,\ldots,c_d=j$ be the corresponding path in the colour graph of its index. We implement the step by the switches $[(c_t,v),(c_{t+1},w)]$, $0\le t<d$. Each internal helper of the path has one source and one target at each of $v$ and $w$. Since the retained paths are vertex-disjoint, the implementation is admissible within each index, and different indices use distinct helpers.

Finally, we verify the asserted bounds. A point in a set $P_v$ has $O(\ell)$ neighbours along internal links of its block, and each internal link has $O(n/h)$ terminals. A colour belongs to $O(n\ell/h)$ internal indices, since each of its $h$ blocks contains $O(n/h^2)$ points in the sets $P_v$. The number of attachment indices having the colour $i$ as a terminal is $O(h\ell |U_i|)$. At a point $x$, the terminal counts of the attachments of $x$ sum to $O(h\ell\,ur)$. At a point of a set $P_v$ in the first or the last layer, the terminal counts of the attachments to it sum to $O((n/w)ur)$, since these attachments come from a single bucket. Thus both the number of indices of any colour and the sum of the terminal counts of the indices at any point are
\[
 O\bigl(n\ell/h+unh^2\ell^2\bigr)=O_\gamma(n^{1-\gamma/24}\ell^2),
\]
where we used $uh^2=O(n^{-\gamma/12})$. Each terminal participates in at most eight listed switches per index. Each support of an original label has size $O(un+n/h)$, each point lies in the supports of $O(un+n/h)$ original labels, and helpers add $O(\log n)$ memberships per incident terminal. Since $n^{1-\gamma/24}\ell^3=O_\gamma(n^{1-\gamma/50})$, the bounds follow.
\end{proof}

\end{document}